\documentclass[11pt]{article}
\usepackage{amsmath,amssymb,amsthm}
\usepackage{xcolor}
\usepackage{authblk}
\usepackage{enumitem}
\usepackage[margin=1in]{geometry}

\newtheorem{theorem}{Theorem}

\newtheorem{conjecture}{Conjecture}
\newtheorem{lemma}{Lemma}
\newtheorem{claim}{Claim}

\usepackage[hyperfootnotes=false]{hyperref}
\hypersetup{
	colorlinks,
	linkcolor={red!60!black},
	citecolor={green!60!black},
	urlcolor={blue!60!black}
}

\usepackage{setspace}
\begin{document}

\title{A short proof of Erd\H{o}s Problem 550}
\author[1,2]{Jiafu He}
\author[1,2]{Yanbo Zhang}
\affil[1]{School of Mathematical Sciences\\ Hebei Normal University\\ Shijiazhuang 050024, China}
\affil[2]{Hebei Research Center of the Basic Discipline Pure Mathematics\\ Shijiazhuang 050024, China}
\date{}
\maketitle
\let\thefootnote\relax\footnotetext{\emph{Email addresses:} {\tt jfhe.edu@gmail.com}, {\tt ybzhang@hebtu.edu.cn}}

\begin{quote}
	{\bf Abstract:} For graphs $G$ and $H$, the Ramsey number $R(G,H)$ is the least integer $N$ such that every red--blue edge-coloring of $K_N$ contains a red copy of $G$ or a blue copy of $H$.
	Write $K(m_1,\ldots,m_s)$ for the complete multipartite graph with part sizes $m_1,\ldots,m_s$.
	We give a short proof of Erd\H{o}s Problem 550: for fixed integers $s\ge2$ and $1\le m_1\le\cdots\le m_s$, every sufficiently large tree $T_n$ on $n$ vertices satisfies
	\[
	R(K(m_1,\ldots,m_s),T_n)
	\le (s-1)\bigl(R(K(m_1,m_2),T_n)-1\bigr)+m_1.
	\]
	
	
\end{quote}

\section{Introduction}
For graphs $G$ and $H$, the Ramsey number $R(G,H)$ is the least integer $N$ such that every red--blue edge-coloring of the complete graph $K_N$ contains a red copy of $G$ or a blue copy of $H$.
Write $T_n$ for a tree on $n$ vertices and $K(m_1,\ldots,m_s)$ for the complete $s$-partite graph with part sizes $m_1,\ldots,m_s$.
Throughout, $s\ge 2$ and $1\le m_1\le\cdots\le m_s$ are fixed integers.

Chv\'atal~\cite{chvatal77} proved that for positive integers $s$ and $n$,
\[
R(K_s,T_n)=(s-1)(n-1)+1.
\]
Erd\H{o}s, Faudree, Rousseau, and Schelp~\cite{erdos85} studied Ramsey numbers of complete multipartite graphs versus sparse graphs.
Their results imply that there exist constants $A>0$ and $0<\varepsilon<1$, depending only on the part sizes, such that for every sufficiently large $n$, 
\[
R(K(m_1,\ldots,m_s),T_n)\le (s-1)(n-1)+An^\varepsilon.
\]
In the bipartite case, the same authors~\cite{erdos88} obtained the bound
\begin{equation}\label{equa}
	R(K(m_1,m_2),T_n)\le n+O\bigl(n^{1-1/m_1}\bigr).
\end{equation}
When $m_1=1$ and $T_n$ is the star $K(1,n-1)$, 
Burr, Faudree, Rousseau, and Schelp~\cite{burr83} proved that for all sufficiently large $n$,
\[
R(K(1,m_2,\ldots,m_s),K(1,n-1))
=(s-1)\bigl(R(K(1,m_2),K(1,n-1))-1\bigr)+1.
\]

For arbitrary trees, Burr, Erd\H{o}s, Faudree, Rousseau, Schelp, Gould, and Jacobson~\cite{burr87} determined the Ramsey number when the two smallest parts are singletons: for all sufficiently large $n$,
\[
R(K(1,1,m_3,\ldots,m_s),T_n)=(s-1)(n-1)+1.
\]
They also conjectured that, for fixed part sizes and all sufficiently large $n$, the Ramsey number $R(K(m_1,\ldots,m_s),T_n)$ can be bounded above in terms of $R(K(m_1,m_2),T_n)$.
Erd\H{o}s, Faudree, Rousseau, and Schelp~\cite{erdos89} later revisited this question and posed the conjecture stated below, now known as Erd\H{o}s Problem~550~\cite{erdos550}.
In the same paper, they proved the case $m_1=1$: for all sufficiently large $n$,
\[
R(K(1,m_2,\ldots,m_s),T_n)
\le (s-1)\bigl(R(K(1,m_2),T_n)-1\bigr)+1.
\]
\begin{conjecture}[\cite{erdos550, burr87, erdos89}]\label{conj}
	Fix integers $s\ge 2$ and $1\le m_1\le\cdots\le m_s$.
	For all sufficiently large $n$,
	\[
	R(K(m_1,\ldots,m_s),T_n)
	\le (s-1)\bigl(R(K(m_1,m_2),T_n)-1\bigr)+m_1.
	\]
\end{conjecture}

Li~\cite{li26} proved Conjecture~\ref{conj} in full generality.
We give a shorter proof using the Erd\H{o}s--S\'os theorem to obtain the edge bound needed for stability.
We then choose one vertex from each part at random and use these vertices to adjust the partition.
Working directly in the finite graph allows us to avoid the compactness argument in Li's proof.
\begin{theorem}\label{thm:main}
	Fix integers $s\ge 2$ and $1\le m_1\le\cdots\le m_s$.
	There exists an integer $n_0$, depending only on $m_1,\ldots,m_s$, such that for every $n\ge n_0$,
	\[
	R(K(m_1,\ldots,m_s),T_n)
	\le (s-1)\bigl(R(K(m_1,m_2),T_n)-1\bigr)+m_1.
	\]
\end{theorem}

\section{Preliminaries}

All graphs are finite and simple.
For a graph $G$, write $V(G)$, $e(G)$, $\chi(G)$, $\delta(G)$, and $\Delta(G)$ for its vertex set, number of edges, chromatic number, minimum degree, and maximum degree, respectively.
For $U\subseteq V(G)$, let $G[U]$ be the subgraph induced by $U$.
A graph is $H$-free if it contains no copy of $H$.

In a red--blue edge-coloring of $G$, let $G_R$ and $G_B$ be the spanning subgraphs formed by the red and blue edges, respectively.
For a vertex $v$ and a vertex set $U$, write $d_R(v,U)$ and $d_B(v,U)$ for the numbers of red and blue neighbors of $v$ in $U$, respectively, and let $e_R(U)$ be the number of red edges within $U$.
The vertex $v$ itself is never counted as a neighbor, and $d_R(v)$ denotes its total red degree.
For vertex sets $S$ and $U$, let $N_R(S,U)$ be the common red neighborhood of $S$ in $U$, with $N_R(\varnothing,U)=U$.

All asymptotic statements are for $n\to\infty$ with the part sizes fixed; the error terms are uniform over the tree $T_n$, the coloring, and the vertices involved.

We use the following three results, the first of which is an application of the stability lemma to edge-colored graphs.

\begin{lemma}[Erd\H{o}s--Simonovits stability~\cite{erdos67,simonovits68}; see also F\"uredi~\cite{furedi15}]\label{lem:stability}
Fix a graph $H$ with $\chi(H)=p+1\ge3$.
For every $\varepsilon>0$, there are $\eta>0$ and an integer $N_0$ such that the following holds.
Let $G$ be a red--blue edge-colored complete graph on $N\ge N_0$ vertices, and suppose that $G_R$ is $H$-free and
\[
e(G_R)\ge\left(\frac{p-1}{2p}-\eta\right)N^2.
\]
Then every partition $V(G)=V_1\dot\cup\cdots\dot\cup V_p$ minimizing $\sum_i e_R(V_i)$ satisfies $\sum_i e_R(V_i)\le\varepsilon N^2$ and $d_R(v,V_i)\le d_R(v,V_j)$ for every $v\in V_i$ and $j\ne i$.
\end{lemma}

\begin{lemma}[Havet, Reed, Stein, and Wood~\cite{havet20}]\label{lem:HRSW}
There is an absolute constant $\gamma\in(0,1)$ such that, for every integer $n\ge2$, every graph $G$ with $\delta(G)\ge(1-\gamma)(n-1)$ and $\Delta(G)\ge n-1$ contains every tree $T_n$.
\end{lemma}

\begin{lemma}[Erd\H{o}s--S\'os theorem; see Riordan and Scott~\cite{riordan26}]\label{lem:ES}
	For every integer $n\ge2$, a graph of average degree greater than $n-2$ contains every tree $T_n$.
\end{lemma}

\section{Proof of the main theorem}

\begin{proof}[Proof of Theorem~\ref{thm:main}]
When $s=2$, the theorem holds trivially.

Assume $s\ge3$, and let $n$ be sufficiently large.
Put $p=s-1$, $H=K(m_1,\ldots,m_s)$, $r=R(K(m_1,m_2),T_n)$, and $N=p(r-1)+m_1$.
Suppose that a red--blue edge-coloring of $G=K_N$ contains neither a red $H$ nor a blue $T_n$.
Since $m_1$ is fixed, \eqref{equa} yields $r=n+o(n)$, and hence $N=pn+o(n)$.
We will delete at most $m_1-1$ vertices and partition the rest into $p$ sets containing no red $K(m_1,m_2)$.

\begin{claim}\label{clm:partition}
There is a partition $V(G)=V_1\dot\cup\cdots\dot\cup V_p$ with $|V_i|=n+o(n)$ for every $i$ and $d_R(v,V_i)\le d_R(v,V_j)$ for every $v\in V_i$ and $j\ne i$.
Writing $\alpha$ for the number of internal red edges and $\beta$ for the number of blue edges between distinct parts, we have $\beta\le\alpha=o(n^2)$.
\end{claim}

\begin{proof}
Since $G_B$ is $T_n$-free, Lemma~\ref{lem:ES} gives
\[
e_R(G)\ge\binom N2-\frac{N(n-2)}2
=\frac{N(N-n+1)}2
\ge\frac{p-1}{2p}N^2.
\]
The last inequality follows from $N/p=r-1+m_1/p\ge n-1$.
The graph $G_R$ is $H$-free and $\chi(H)=p+1$, so Lemma~\ref{lem:stability} applies.
Choose a partition minimizing the number of internal red edges, as in that lemma, and let $\alpha$ and $\beta$ be its edge counts from the claim.
For every fixed $\varepsilon>0$, the same minimum value satisfies $\alpha\le\varepsilon N^2$ once $n$ is sufficiently large, so $\alpha=o(N^2)=o(n^2)$.
The degree comparison is also part of Lemma~\ref{lem:stability}.

Counting red edges within and between the parts, and using $\sum_i|V_i|=N$, we have
\[
e_R(G)=\alpha+\sum_{i<j}|V_i||V_j|-\beta,
\]
\[
\sum_{i<j}|V_i||V_j|
=\frac12\left(N^2-\sum_i|V_i|^2\right)\
=\frac{p-1}{2p}N^2-\frac12\sum_i\left(|V_i|-\frac Np\right)^2.
\]
Together with the lower bound on $e_R(G)$, this gives
\[
\frac12\sum_i\left(|V_i|-\frac Np\right)^2+\beta
\le\alpha=o(n^2).
\]
All terms on the left are nonnegative, so $|V_i|=N/p+o(n)=n+o(n)$ for every $i$, and $\beta\le\alpha$.
\end{proof}

Fix the partition from Claim~\ref{clm:partition} for the rest of the proof.

\begin{claim}\label{clm:blue-degree}
Every vertex $v$ satisfies $d_B(v)\le n+o(n)$.
\end{claim}

\begin{proof}
Let $\gamma$ be given by Lemma~\ref{lem:HRSW}, and let $A$ consist of the vertices having at most $\gamma n/2$ red neighbors in their own part.
The internal red degrees sum to $2\alpha$, so $N-|A|\le4\alpha/(\gamma n)=o(n)$.
For $u\in A\cap V_i$, we have
\[
d_B(u,A\cap V_i)\ge|V_i|-1-\gamma n/2-(N-|A|)=(1-\gamma/2)n-o(n)\ge(1-\gamma)(n-1)
\]
for sufficiently large $n$.
Here we exclude $u$ itself, its internal red neighbors, and all vertices outside $A$.
If $d_B(v,A)\ge n-1$ for some vertex $v$, consider $G'=G_B[A\cup\{v\}]$.
Every vertex in $A$ retains the preceding degree bound.
Thus $\delta(G')\ge(1-\gamma)(n-1)$ and $\Delta(G')\ge n-1$, with the latter witnessed by $v$.
Lemma~\ref{lem:HRSW} gives a blue $T_n$, a contradiction.
Hence $d_B(v,A)\le n-2$ for every $v$, and $d_B(v)\le n-2+N-|A|=n+o(n)$.
\end{proof}

We next use $\beta=o(n^2)$ to select red edges between prescribed subsets of the parts.

\begin{claim}\label{clm:selection}
Fix a nonempty set $I\subseteq\{1,\ldots,p\}$, a constant $\rho>0$, and positive integers $q_i$ for $i\in I$.
Suppose that $X_i\subseteq V_i$ satisfies $|X_i|\ge\rho n$ for each $i\in I$, and that $Z$ is a vertex set whose size is bounded independently of $n$.
For sufficiently large $n$, there are sets $Y_i\subseteq X_i\setminus Z$ with $|Y_i|=q_i$ such that every edge between distinct $Y_i$ is red.
\end{claim}

\begin{proof}
For sufficiently large $n$, each $X_i\setminus Z$ has size at least $\rho n/2\ge q_i$.
Choose each $Y_i$ uniformly from the $q_i$-element subsets of $X_i\setminus Z$, independently for different $i$.
A blue edge with endpoints in $X_i\setminus Z$ and $X_j\setminus Z$, where $i\ne j$, is selected with probability
\[
\frac{q_iq_j}{|X_i\setminus Z|\,|X_j\setminus Z|}
\le\frac{4(\max_{i\in I}q_i)^2}{\rho^2n^2}.
\]
There are at most $\beta$ such edges, so the union bound makes the probability of selecting any of them at most
\[
\frac{4\beta(\max_{i\in I}q_i)^2}{\rho^2n^2}=o(1)<1.
\]
Some choice has all edges between distinct selected sets red, and it avoids $Z$ by construction.
\end{proof}

Order the vertices as $u_1,\ldots,u_N$ so that $d_1\ge\cdots\ge d_N$, where $d_\ell=d_R(u_\ell,V_i)/|V_i|$ when $u_\ell\in V_i$.
Thus $0\le d_\ell\le1$.
Choose $v_i$ independently and uniformly from $V_i$, and put $U=\{v_1,\ldots,v_p\}$.
For a fixed integer $k\ge m_1$, let
\[
f(U)=|\{\ell\le k:d_R(u_\ell,U)=p\}|\quad \text{and}\quad g(U)=|\{\ell\le k:d_R(u_\ell,U)\le p-2\}|.
\]
For a vertex outside $U$, the condition counted by $g(U)$ is equivalent to having at least two blue neighbors in $U$.

\begin{claim}\label{clm:expectations}
For every $u_\ell\in V_i$, we have $\sum_{j\ne i}d_B(u_\ell,V_j)/|V_j|\le d_\ell+o(1)$, uniformly over the vertices.
Moreover, for every fixed $k\ge m_1$,
\[
4^{1-p}\sum_{\ell=1}^{k}d_\ell\le\mathbb E f(U)\le m_1-1+o(1),
\qquad \mathbb E g(U)\le m_1-1+o(1).
\]
\end{claim}

\begin{proof}
For $u_\ell\in V_i$, its internal blue degree is $(1-d_\ell)|V_i|-1=(1-d_\ell)n+o(n)$.
By Claim~\ref{clm:blue-degree}, it has at most $d_\ell n+o(n)$ blue neighbors outside $V_i$, so
\[
\sum_{j\ne i}\frac{d_B(u_\ell,V_j)}{|V_j|}
\le\frac{d_\ell n+o(n)}{\min_{j\ne i}|V_j|}
=d_\ell+o(1).
\]
In each other part, at least a proportion $1-d_\ell-o(1)$ of the vertices are red neighbors of $u_\ell$.
The degree comparison in Claim~\ref{clm:partition} also gives a lower bound of $d_\ell|V_i|/|V_j|=d_\ell-o(1)$.
Consequently, for $j\ne i$ and sufficiently large $n$, we have $d_R(u_\ell,V_j)/|V_j|\ge\max\{d_\ell,1-d_\ell\}-o(1)\ge1/4$.
Independence gives
\[
\mathbb P\bigl(d_R(u_\ell,U)=p\bigr)
=d_\ell\prod_{j\ne i}\frac{d_R(u_\ell,V_j)}{|V_j|}
\ge4^{1-p}d_\ell.
\]
Summing over $\ell\le k$ proves the lower bound on $\mathbb E f(U)$.

Fix an $m_1$-element set $S\subseteq\{u_1,\ldots,u_k\}$.
For every fixed $\rho>0$ and sufficiently large $n$, some $i$ satisfies $|N_R(S,V_i)|<\rho|V_i|$.
Otherwise, Claim~\ref{clm:partition} gives $|N_R(S,V_i)|\ge\rho n/2$ in every part.
Apply Claim~\ref{clm:selection} with parameter $\rho/2$, excluded set $Z=S$, and prescribed sizes $m_2,\ldots,m_s$ in these $p$ common neighborhoods.
The selected sets have all edges between them red and all edges to $S$ red.
Together with $S$ as the part of size $m_1$, they form a red $H$, a contradiction.
It follows that
\[
\mathbb P\bigl(v_i\in N_R(S,V_i)\text{ for every }i\bigr)
=\prod_{i=1}^{p}\frac{|N_R(S,V_i)|}{|V_i|}=o(1).
\]
If $f(U)\ge m_1$, one of the $\binom{k}{m_1}$ possible sets $S$ is red-adjacent to every vertex of $U$.
The union bound gives $\mathbb P(f(U)\ge m_1)\le\binom{k}{m_1}\cdot o(1)=o(1)$, and hence
\[
\mathbb E f(U)\le m_1-1+k\,\mathbb P(f(U)\ge m_1)=m_1-1+o(1).
\]

For every choice of $U$, we also have
\[
g(U)\le f(U)+\sum_{\ell=1}^{k}\bigl(p-1-d_R(u_\ell,U)\bigr).
\]
A vertex with $p$, $p-1$, or at most $p-2$ red neighbors in $U$ contributes, respectively, $1-1=0$, $0$, or at least $1$ to the right-hand side.
This proves the inequality, including when a representative belongs to the first $k$ vertices, since it is not its own neighbor.
By Claim~\ref{clm:blue-degree} and $|V_i|=n+o(n)$,
\[
\mathbb E d_R(u_\ell,U)=\sum_{i=1}^{p}\frac{d_R(u_\ell,V_i)}{|V_i|}=\frac{N-1-d_B(u_\ell)}n+o(1)\ge p-1-o(1).
\]
Taking expectations in the preceding pointwise inequality, with $k$ fixed, gives
\[
\mathbb E g(U)
\le\mathbb E f(U)+\sum_{\ell=1}^{k}\bigl(p-1-\mathbb E d_R(u_\ell,U)\bigr)
\le m_1-1+o(1).
\]
This proves the claim.
\end{proof}

Put $C=4^{p-1}m_1$ and $m=m_1+m_2$.

\begin{claim}\label{clm:parameters}
For sufficiently large $n$, there are integers $m_1\le h<k$ and a constant $\delta=1/(4m_1p(h+1)^m)$ such that
\[
\sum_{h<\ell\le k}d_\ell<\frac1{4m_1},\qquad\frac{mC}{k}<\frac\delta2,\qquad d_\ell\le\frac{C}{k}\ \text{for every}\ \ell>k.
\]
\end{claim}

\begin{proof}
Choose fixed integers $h_0=m_1<h_1<\cdots<h_{4m_1C+1}$ such that $h_{a+1}>8m_1pmC(h_a+1)^m$ for $0\le a\le4m_1C$.
For sufficiently large $n$, we have $h_{4m_1C+1}<N$, and Claim~\ref{clm:expectations} gives
\[
\sum_{\ell=1}^{h_{4m_1C+1}}d_\ell
\le4^{p-1}(m_1-1+o(1))<C.
\]
The $4m_1C+1$ intervals $(h_a,h_{a+1}]$ are disjoint and the $d_\ell$ are nonnegative, so their sums have total less than $C$.
Thus, for some $0\le a\le4m_1C$,
\[
\sum_{h_a<\ell\le h_{a+1}}d_\ell
<\frac{C}{4m_1C+1}
<\frac1{4m_1}.
\]
Set $h=h_a$, $k=h_{a+1}$, and $\delta=1/(4m_1p(h+1)^m)$.
The choice of $h_{a+1}$ gives $mC/k<1/(8m_1p(h+1)^m)=\delta/2$.
For $\ell>k$, the ordering gives $kd_\ell\le d_1+\cdots+d_k<C$.
Finally, $m_1\le h<k\le h_{4m_1C+1}$, so $h$, $k$, and $1/\delta$ have bounds depending only on the part sizes.
\end{proof}

Choose $h$, $k$, and $\delta$ as in Claim~\ref{clm:parameters}.
They belong to the fixed finite list constructed in its proof, so the estimates in Claim~\ref{clm:expectations} for fixed $k$ hold uniformly for this choice.
For each $i$, let $W_i$ consist of the vertices in $V_i\setminus\{u_1,\ldots,u_h\}$ that are red-adjacent to every $u_\ell\notin V_i$ with $h<\ell\le k$.

\begin{claim}\label{clm:transversal}
There exist vertices $v_i\in W_i$ $(1\le i\le p)$ such that $U=\{v_1,\ldots,v_p\}$ satisfies $g(U)\le m_1-1$.
Moreover, for each $i$ and each $S\subseteq\{u_1,\ldots,u_h\}$ with $|S|\le m$, $v_i\in N_R(S,W_i)$ implies $|N_R(S,W_i)|\ge\delta|V_i|$.
\end{claim}

\begin{proof}
Choose each $v_i$ independently and uniformly from the original part $V_i$.
If $v_i\notin W_i$, then it is among the first $h$ vertices or is blue-adjacent to some $u_\ell\notin V_i$ with $h<\ell\le k$.
By Claims~\ref{clm:expectations} and~\ref{clm:parameters}, the union bound gives
\[
\begin{aligned}
\mathbb P\bigl(v_i\notin W_i\text{ for some }i\bigr)
&\le\frac{h}{\min_i|V_i|}+\sum_{h<\ell\le k}\ \sum_{j:\,u_\ell\notin V_j}\frac{d_B(u_\ell,V_j)}{|V_j|}\\
&\le o(1)+\sum_{h<\ell\le k}d_\ell
<\frac1{4m_1}+o(1).
\end{aligned}
\]

For fixed $i$ and $S$ with $|N_R(S,W_i)|<\delta|V_i|$, the probability that $v_i$ lies in this neighborhood is less than $\delta$.
There are at most $(h+1)^m$ sets $S\subseteq\{u_1,\ldots,u_h\}$ with $|S|\le m$: list their indices increasingly and pad with zeros to length $m$.
The union bound shows that the probability of any required implication failing is at most $p(h+1)^m\delta=1/(4m_1)$.
These probabilities are computed for the original choices from the $V_i$, without conditioning on membership in the $W_i$.

Finally, Markov's inequality gives $\mathbb P(g(U)\ge m_1)\le\mathbb E g(U)/m_1$.
Combining these three failure bounds with Claim~\ref{clm:expectations}, we obtain
\[
\begin{aligned}
\mathbb P(\text{some requirement fails})
&\le\frac{\mathbb E g(U)}{m_1}+\frac1{4m_1}+\frac1{4m_1}+o(1)\\
&\le\frac{m_1-1}{m_1}+\frac1{2m_1}+o(1)<1.
\end{aligned}
\]
Hence a choice satisfying all requirements exists.
\end{proof}

Fix such a set $U$.
It avoids the first $h$ vertices because each $v_i$ belongs to $W_i$.
Delete every vertex among the first $h$ having at least two blue neighbors in $U$.
Each deleted vertex has at most $p-2$ red neighbors in $U$ and is counted by $g(U)$, so at most $m_1-1$ vertices are deleted.
Assign each remaining vertex among the first $h$ to part $i$ if its unique blue neighbor in $U$ is $v_i$, and assign those with no blue neighbors arbitrarily.
Leave all vertices with index greater than $h$ in their original parts, and denote the new parts by $V_1',\ldots,V_p'$.
Every retained vertex among the first $h$ assigned to $V_i'$ is red-adjacent to all $v_j$ with $j\ne i$.

\begin{claim}\label{clm:new-parts}
No new part $V_i'$ contains a red $K(m_1,m_2)$.
\end{claim}

\begin{proof}
Suppose that such a copy has vertex set $S\subseteq V_i'$, where $|S|=m$, and put $S_0=S\cap\{u_1,\ldots,u_h\}$.
Fix $j\ne i$.
The assignment rule gives $v_j\in N_R(S_0,W_j)$, so Claim~\ref{clm:transversal} implies
\[
|N_R(S_0,W_j)|\ge\delta|V_j|.
\]
This also holds when $S_0=\varnothing$, since $N_R(\varnothing,W_j)=W_j$.

Every $u_\ell\in S$ with $h<\ell\le k$ remains in $V_i$ and is red-adjacent to all of $W_j$ by the definition of $W_j$.
Such a vertex excludes no candidate from this common neighborhood.
If $u_\ell\in S$ has $\ell>k$, then $u_\ell\in V_i$, and Claims~\ref{clm:expectations} and~\ref{clm:parameters} give $d_B(u_\ell,V_j)/|V_j|\le d_\ell+o(1)\le C/k+o(1)$.
There are at most $m$ such vertices, each excluding at most $(C/k+o(1))|V_j|$ candidates, so
\[
|N_R(S,W_j)|\ge\left(\delta-\frac{mC}{k}-o(1)\right)|V_j|>\frac\delta2|V_j|\ge\frac\delta4n.
\]
For each pair $(h,k)$ in the fixed finite list and sufficiently large $n$, we have $mC/k+o(1)<\delta/2$, which justifies the strict inequality.

Since $p\ge2$, apply Claim~\ref{clm:selection} to these common neighborhoods in the $p-1$ parts other than $V_i$, with parameter $\delta/4$ and excluded set $Z=S$.
Prescribe sizes $m_3,\ldots,m_s$ in those parts.
The selected sets avoid $S$, have all edges between them red, and have all edges to $S$ red.
Together with the red $K(m_1,m_2)$ on $S$, they form a red $H$, a contradiction.
\end{proof}

By Claim~\ref{clm:new-parts} and the absence of a blue $T_n$, the definition of $r$ gives $|V_i'|\le r-1$ for every $i$.
Since at most $m_1-1$ vertices were deleted,
\[
N-m_1+1\le\sum_{i=1}^{p}|V_i'|\le p(r-1)=N-m_1,
\]
a contradiction.
\end{proof}

\textbf{AI statement.} The authors used ChatGPT (OpenAI) to refine proof strategies, check for potential gaps in the proofs, and assist with translation and language polishing. The authors have independently verified all proofs and take full responsibility for the content and correctness of this paper.


\begin{thebibliography}{99}
\renewcommand{\baselinestretch}{1}
\small
\setlength{\itemsep}{2pt}

	\bibitem{erdos550}
	T. F. Bloom, Erd\H{o}s Problem~\#550, \emph{Erd\H{o}s Problems}, \url{https://www.erdosproblems.com/550}.
	
	\bibitem{burr87}
	S. A. Burr, P. Erd\H{o}s, R. J. Faudree, C. C. Rousseau, R. H. Schelp, R. J. Gould, and M. S. Jacobson, Goodness of trees for generalized books, \emph{Graphs Combin.} \textbf{3} (1987), 1--6.
	
	\bibitem{burr83}
	S. A. Burr, R. J. Faudree, C. C. Rousseau, and R. H. Schelp, On Ramsey numbers involving starlike multipartite graphs, \emph{J. Graph Theory} \textbf{7} (1983), 395--409.
	
	\bibitem{chvatal77}
	V. Chv\'atal, Tree-complete graph Ramsey numbers, \emph{J. Graph Theory} \textbf{1} (1977), 93.
	
	\bibitem{erdos67}
	P. Erd\H{o}s, Some recent results on extremal problems in graph theory, in \emph{Theory of Graphs} (International Symposium, Rome, 1966), Gordon and Breach, New York, 1967, 117--123.
	
	\bibitem{erdos85}
	P. Erd\H{o}s, R. J. Faudree, C. C. Rousseau, and R. H. Schelp, Multipartite graph--sparse graph Ramsey numbers, \emph{Combinatorica} \textbf{5} (1985), 311--318.
	
	\bibitem{erdos88}
	P. Erd\H{o}s, R. J. Faudree, C. C. Rousseau, and R. H. Schelp, Extremal theory and bipartite graph--tree Ramsey numbers, \emph{Discrete Math.} \textbf{72} (1988), 103--112.
	
	\bibitem{erdos89}
	P. Erd\H{o}s, R. J. Faudree, C. C. Rousseau, and R. H. Schelp, Multipartite graph--tree Ramsey numbers, \emph{Ann. New York Acad. Sci.} \textbf{576} (1989), 146--154.
	
	\bibitem{furedi15}
	Z. F\"uredi, A proof of the stability of extremal graphs, Simonovits' stability from Szemer\'edi's regularity, \emph{J. Combin. Theory Ser. B} \textbf{115} (2015), 66--71.
	
	\bibitem{havet20}
	F. Havet, B. Reed, M. Stein, and D. R. Wood, A variant of the Erd\H{o}s--S\'os conjecture, \emph{J. Graph Theory} \textbf{94} (2020), 131--158.
	
	\bibitem{li26}
	E. Li, A resolution of Erd\H{o}s Problem~550 on tree versus complete multipartite Ramsey numbers, preprint, arXiv:2606.23659v2, 2026.
	
	\bibitem{riordan26}
	O. Riordan and A. Scott, A short proof of the Erd\H{o}s--S\'os conjecture, preprint, arXiv:2609.15893v3, 2026.
	
	\bibitem{simonovits68}
	M. Simonovits, A method for solving extremal problems in graph theory, stability problems, in \emph{Theory of Graphs} (Proceedings of the Colloquium, Tihany, 1966), Academic Press, New York, 1968, 279--319.

\end{thebibliography}
\end{document}